\RequirePackage{fix-cm}
\documentclass[11pt,a4paper]{article}
\usepackage[no-math]{fontspec}
\usepackage{amsmath,amssymb,amsthm}
\usepackage[margin=25mm,top=23.5mm,bottom=23.5mm,headheight=15pt,headsep=6mm]{geometry}
\usepackage{tikz,graphicx,caption,microtype}
\usetikzlibrary{arrows.meta}
\definecolor{ink}{HTML}{213E5A}
\definecolor{redrow}{HTML}{B23C2A}
\definecolor{bluecol}{HTML}{175C98}
\definecolor{vertex}{HTML}{142B40}
\definecolor{guide}{HTML}{00645D}
\definecolor{refink}{HTML}{792820}
\usepackage[hyperfootnotes=false,colorlinks,linkcolor=ink,citecolor=refink,urlcolor=ink,
 pdftitle={A Proof of the Crossing Number Conjecture for Cm □ Cn},
 pdfauthor={Zhangdong Ouyang, Yuanqiu Huang and Jing Wang},
 pdfkeywords={crossing number, Cartesian product, toroidal grid, zip product}]{hyperref}
\newtheorem{theorem}{Theorem}
\newtheorem{lemma}{Lemma}
\newtheorem{prop}{Proposition}
\newtheorem{claim}{Claim}
\newtheorem{property}{Property}
\newcommand{\CR}{\operatorname{cr}}
\newcommand{\cdraw}{\operatorname{cr}_{D}}
\newcommand{\co}{\operatorname{cr}_{\mathrm{cf}}}
\newcommand{\cp}{\mathbin{\Box}}
\newcommand{\RR}{\mathcal R}
\newcommand{\BB}{\mathcal B}
\newcommand{\vtx}[1]{\fill[vertex] #1 circle(1.7pt);}
\newcommand{\para}[1]{\par\smallskip\noindent\textit{#1.}\enspace}
\newcommand{\mail}[1]{\href{mailto:#1}{{#1}}}
\newcommand{\fig}[1]{Fig.~\ref{#1}}
\tikzset{row/.style={redrow,line width=.85pt},col/.style={bluecol,line width=.85pt},
 way/.style={guide,line width=1pt,->},every picture/.style={line cap=round,line join=round,font=\small}}
\begin{document}
\thispagestyle{plain}
\begin{center}
{\LARGE\bfseries A Proof of the Crossing Number\\[4pt]
Conjecture for $C_m\cp C_n$\par}
\vspace{23pt}
{\large Zhangdong Ouyang$^{1}$,\quad Yuanqiu Huang$^{2,*}$\quad and\quad Jing Wang$^{3}$\par}
\vspace{6pt}
{\small
$^{1}$School of Mathematics and Statistics, Hunan First Normal University,\\
Changsha 410205, P.R. China\quad \mail{oymath@163.com}\\[3pt]
$^{2}$Department of Mathematics, Hunan Normal University,\\
Changsha 410081, P.R. China\quad \mail{hyqq@hunnu.edu.cn}\\[3pt]
$^{3}$Department of Mathematics, Changsha University,\\
Changsha 410022, P.R. China\quad \mail{wangjing@ccsu.edu.cn}\par}
\end{center}
\begingroup
\renewcommand{\thefootnote}{\fnsymbol{footnote}}
\footnotetext[1]{Corresponding author (Y.~Huang).}
\footnotetext[0]{This work was supported by the National Natural Science Foundation of China
(Grant Nos.~12371346, 12271157 and 12601661).}
\endgroup
\begin{abstract}
We prove that $\CR(C_m\cp C_n)=(m-2)n$ for all integers $3\le m\le n$,
as conjectured by Harary, Kainen and Schwenk in 1973. The proof uses
a cyclic zip product lemma and a bound on the number of disjoint
arcs that join two cycles and border the same region.
\end{abstract}

\section{Introduction}\label{intro}
All graphs considered in this paper are simple, finite, connected, and undirected.
In a \emph{drawing} $D$ of a graph $G$, the vertices are represented by
distinct points in the plane and the edges by simple arcs joining their
endvertices. No edge passes through a vertex other than its ends.
Edge interiors meet in finitely many transverse crossings, each involving
just two edges. We may equivalently draw $G$ on the sphere.

We denote by $\cdraw(G)$ the number of crossings in $D$. The
\emph{crossing number} $\CR(G)$ of $G$ is the minimum of $\cdraw(G)$
over all drawings $D$ of $G$. A drawing attaining this minimum is
called an \emph{optimal drawing}. A drawing is \emph{good} if adjacent
edges do not cross and any two edges cross at most once. Every graph
has a good optimal drawing~\cite{K05,OHD}.

Let $A,B,C$ be pairwise disjoint subsets of $E(G)$. We denote by
$\cdraw(A)$ the number of crossings among the edges of $A$ and by
$\cdraw(A,B)$ the number of crossings between an edge of $A$ and an
edge of $B$. It follows immediately that
\begin{align}
 \cdraw(A\cup B)&=\cdraw(A)+\cdraw(B)+\cdraw(A,B),\label{union}\\
 \cdraw(A,B\cup C)&=\cdraw(A,B)+\cdraw(A,C).\label{split}
\end{align}
We identify subgraphs, possibly disconnected, with their edge sets.
The \emph{weight} $w(H)$ of a subgraph $H$ is the number of crossings
lost when its edges are deleted from $D$.

Let $C_n$ denote the cycle of order $n$ and $\cp$ the Cartesian product
of graphs. In 1973 Harary, Kainen and Schwenk~\cite{HKS} used the graphs
$C_m\cp C_n$ to show that toroidal graphs can have arbitrarily large
crossing number. For $3\le m\le n$ they gave a drawing of $C_m\cp C_n$
with $(m-2)n$ crossings and conjectured that this drawing is optimal.

Ringeisen and Beineke~\cite{RB} settled the case $m=3$.
For $m=4,5,6,7$, the square cases were settled
in~\cite{DR,RT,ARR6,ARR7}, respectively, and the results for all
$n\ge m$ appear in~\cite{BR,KRS,RS,AR}, respectively.
Using arrangements~\cite{AR}, Glebsky and Salazar~\cite{GS} proved
the conjecture for $n\ge m(m+1)$ and lowered this threshold to
$(m+1)(m+2)/2$ in their concluding remarks.

Salazar and Ugalde~\cite{SU} obtained the lower bound $(0.8-\varepsilon)mn$
for every $\varepsilon>0$, all sufficiently large $m$ and all $n\ge m$.

We shall use the two natural families of cycles in $G=C_m\cp C_n$.
Write the vertices of $G$ as $(i,j)\in\mathbb Z_m\times\mathbb Z_n$.
Two vertices are adjacent if they agree in one coordinate and
differ by $\pm1$ in the other. Fixing $j$ gives a red $m$-cycle
$R_j$, called a \emph{row}, and fixing $i$ gives a blue $n$-cycle
$B_i$, called a \emph{column}. The blue edges joining $R_j$ to
$R_{j+1}$ form a matching $M_j$ with one edge in each column.
Write $\RR$ and $\BB$ for the sets of red and blue edges.
A crossing between a red and a blue edge is \emph{mixed}.

For distinct rows $X,Y$ put $k(X,Y)=\cdraw(X,Y)$. We say that $X$
and $Y$ \emph{meet} if $k(X,Y)>0$ and are \emph{disjoint} otherwise.
By~\eqref{union} and~\eqref{split},
\[
 w(X)=\cdraw(X)+\cdraw(X,\BB)+\sum_{Y\ne X}k(X,Y).
\]
The faces of a subdrawing are those of its \emph{planarization}, obtained
by replacing each crossing by a vertex of degree four. The planarization
of $X$ may have parallel edges, but it is Eulerian, so its faces can be
two-coloured. As we traverse $Y$,
the colour changes at each crossing with $X$. Hence $k(X,Y)$ is even.
This argument allows self-crossings. The same conventions apply to columns.

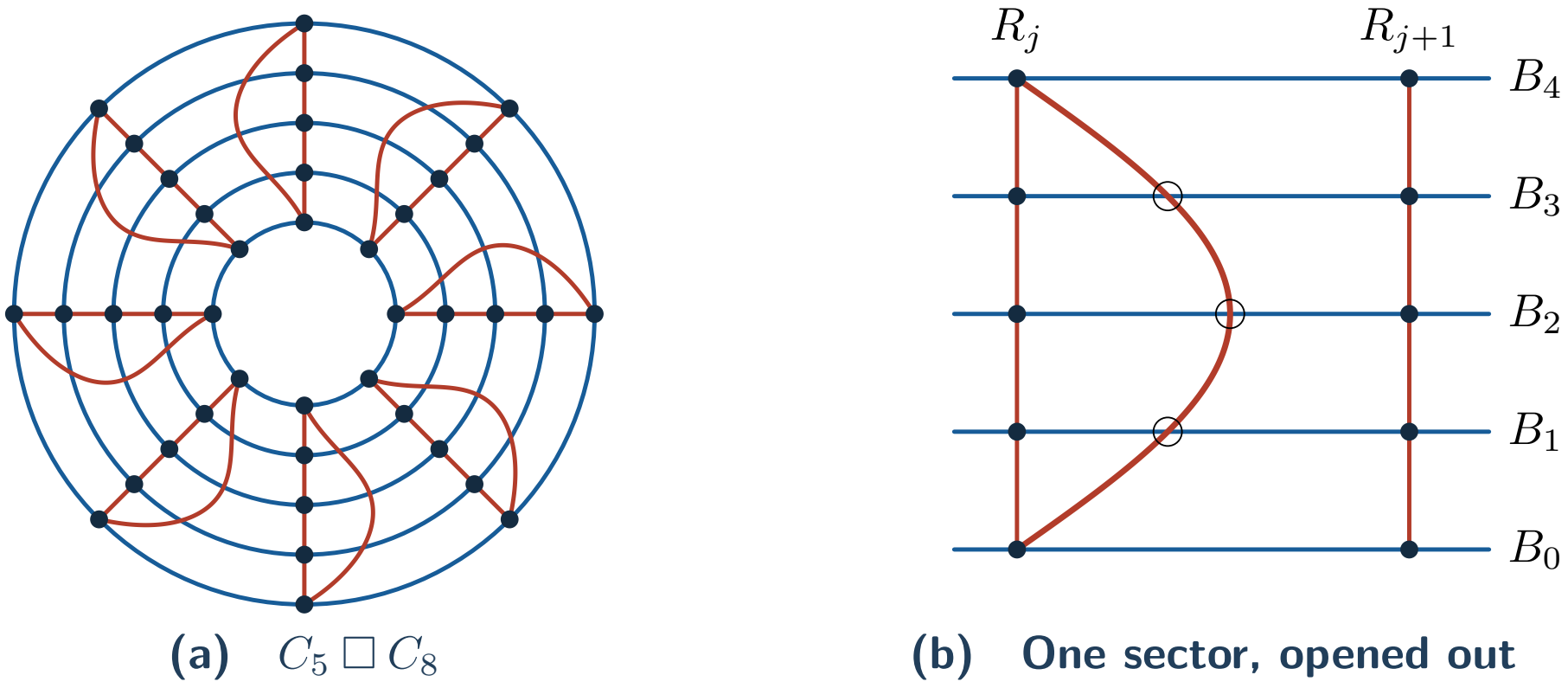
\begin{figure}[!ht]
\centering
\begin{tikzpicture}[dot/.style={fill=vertex},row/.style={draw=redrow,line width=.93pt},
  col/.style={draw=bluecol,line width=.93pt}]
\foreach\r in {.70,1.08,1.46,1.84,2.22}{\draw[col](0,0)circle(\r);}
\foreach\a in {0,45,...,315}{
 \draw[row](\a:.70)--(\a:2.22);
 \draw[row] plot[domain=0:1,samples=65,smooth,variable=\t]
     ({\a+20*sin(180*\t)}:{.70+1.52*\t});
 \foreach\r in {.70,1.08,1.46,1.84,2.22}{\fill[dot](\a:\r)circle(1.95pt);}}
\node[ink] at(0,-2.62){\textsf{\bfseries (a)}\quad $C_5\cp C_8$};
\begin{scope}[xshift=5.45cm]
\foreach\y/\i in {-1.8/0,-.9/1,0/2,.9/3,1.8/4}{
 \draw[col](-.48,\y)--(3.61,\y)node[right,black]{$B_\i$};}
\draw[row] (0,-1.8)--(0,1.8) (3,-1.8)--(3,1.8);
\draw[row,line width=1.3pt] plot[domain=0:1,samples=65,smooth,variable=\t]
     ({1.63*sin(180*\t)},{3.6*\t-1.8});
\foreach\y in {-1.8,-.9,0,.9,1.8}{
 \foreach\x in {0,3}{\fill[dot](\x,\y)circle(1.95pt);}}
\foreach\t in {.25,.50,.75}{
 \draw[black,line width=.35pt]({1.63*sin(180*\t)},{3.6*\t-1.8})circle(3.1pt);}
\node[above]at(0,1.86){$R_j$};
\node[above]at(3,1.86){$R_{j+1}$};
\node[ink] at(1.5,-2.62){\textsf{\bfseries (b)\quad One sector, opened out}};
\end{scope}
\end{tikzpicture}
\caption{A drawing of $C_5\cp C_8$ with $24$ crossings. The closing edge of $R_j$ crosses three circles in (b).}\label{upper}
\end{figure}

The drawing of Harary, Kainen and Schwenk is illustrated in \fig{upper}.
Draw the $m$ columns as concentric circles.
In each of $n$ sectors join corresponding vertices along a radius.
The closing edge of each row crosses the $m-2$ intermediate circles
once each. Thus $\CR(C_m\cp C_n)\le(m-2)n$.

In this drawing the rows are pairwise disjoint, as are the columns.
Salazar~\cite[Theorem~1]{Sal} proved the lower bound $(m-2)n$ if either
the rows or the columns are pairwise disjoint. Juarez and
Salazar~\cite{JS} showed that this bound still holds if self-crossings
of rows and columns are ignored. Felsner et al.~\cite{FKKM}
proved the same bound for drawings in which each edge is crossed at
most once.

Bokal~\cite{BP,BT} and Ouyang et al.~\cite{OHD} used the zip product
to study crossing numbers of Cartesian products with paths and trees.
In the product of $C_m$ with a path, deleting the matching between
two consecutive rows separates the graph into two shorter strips.
In $C_m\cp C_n$, deleting $M_j$ leaves a single strip whose ends
need not be accessible from a common face of the remaining drawing.
To deal with this difficulty, we introduce a cyclic version of the
zip product and prove the following theorem.

\begin{theorem}\label{main}
For all integers $3\le m\le n$,
\[
                   \CR(C_m\cp C_n)=(m-2)n.
\]
\end{theorem}

We define the cyclic zip product in Section~\ref{prelim}. In
Section~\ref{units} we state and prove the Cyclic Zip Product Lemma.
The proof counts disjoint arcs in a common face of two rows. In
Section~\ref{reduce} we show that an optimal drawing of a smallest
counterexample to Theorem~\ref{main} satisfies both hypotheses of the
lemma, after interchanging rows and columns if necessary.

\section{The cyclic zip product}\label{prelim}
\begingroup
\setlength{\intextsep}{5.5pt plus 2pt minus 1.5pt}
\captionsetup{skip=3pt}
Take $s$ disjoint copies of $C_m$, each labelled $0,\ldots,m-1$ in
cyclic order. Join equally labelled vertices of successive copies.
Add two vertices $p,q$, called \emph{caps}, adjacent to every vertex
of the first and last copies, respectively. Denote the resulting
graph by $T_s$.

Let $\co(T_s)$ be the minimum number of crossings in a drawing of $T_s$
in which $p$ and $q$ are incident with a common face. Cutting the
sphere along an arc joining the caps in this face gives a drawing in
a closed disc meeting its boundary only at the caps. Conversely,
any such disc drawing has cofacial caps. The restriction matters even
for $T_1$, which is planar with its caps on opposite sides of the
cycle (\fig{capfig}).

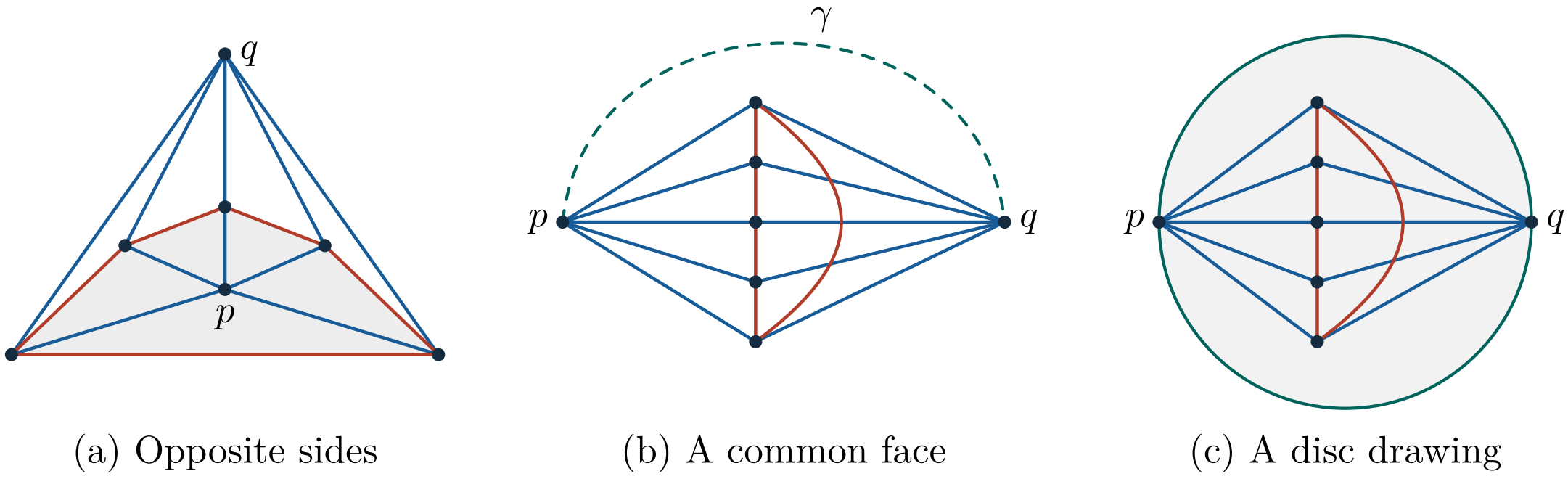
\begin{figure}[!ht]
\centering
\begin{tikzpicture}[x=.69cm,y=.69cm]
\begin{scope}
\coordinate (P) at (0,-.89);
\coordinate (Q) at (0,2.22);
\coordinate (A0) at (-2.82,-1.75);
\coordinate (A1) at (-1.32,-.31);
\coordinate (A2) at (0,.20);
\coordinate (A3) at (1.32,-.31);
\coordinate (A4) at (2.82,-1.75);
\fill[black!7](A0)--(A1)--(A2)--(A3)--(A4)--cycle;
\foreach\i in {0,...,4}{\draw[col](P)--(A\i)--(Q);}
\draw[row](A0)--(A1)--(A2)--(A3)--(A4)--cycle;
\foreach\i in {0,...,4}{\vtx{(A\i)}}
\vtx{(P)}\vtx{(Q)}
\node[right]at(Q){$q$};\node at(0,-1.26){$p$};
\node at(0,-3.05){(a) Opposite sides};
\end{scope}
\foreach\xx/\r in {7.38/2.92,14.8/2.46}{
\begin{scope}[shift={(\xx,0)}]
\ifdim\r pt>2.6pt
\draw[guide,dashed,thick](-\r,0)..controls(-2.58,3.15)and(2.58,3.15)..(\r,0);
\node[above]at(.5,2.32){$\gamma$};
\node at(0,-3.05){(b) A common face};
\else
\filldraw[fill=black!5,draw=guide,thick](0,0)circle(2.46);
\node at(0,-3.05){(c) A disc drawing};
\fi
\foreach\j in {0,...,4}{\draw[col](-\r,0)--(-.37,1.58-.79*\j)--(\r,0);}
\draw[row](-.37,1.58)--(-.37,-1.58)..controls(1.14,-.46)and(1.14,.46)..(-.37,1.58);
\foreach\j in {0,...,4}{\vtx{(-.37,1.58-.79*\j)}}
\vtx{(-\r,0)}\vtx{(\r,0)}
\node[left]at(-\r,0){$p$};\node[right]at(\r,0){$q$};
\end{scope}}
\end{tikzpicture}
\caption{The two caps of $T_1$ for $m=5$. Cutting along $\gamma$ in (b) gives the disc drawing in (c).}\label{capfig}
\end{figure}

\begin{prop}\label{strip}
For $m\ge3$ and $s\ge1$, $\co(T_s)=s(m-2)$.
\end{prop}
\begin{proof}
Draw the $m$ paths from $p$ to $q$ side by side. In each row the
closing edge crosses the $m-2$ inner paths once each, as in
\fig{stripfig}(a). This gives the upper bound.

For the reverse inequality, take a disc drawing with $x$ crossings
and place the caps on opposite sides of a rectangle. Remove a small
half-disc about each cap. Place $2t$ copies side by side, reflecting
alternate copies from left to right. At each join, two copies of
the same cap face each other, so the exposed ends have the same
order from top to bottom. This holds also at the last join since
the number of copies is even. Joining equally labelled ends in an
annulus gives a drawing of $C_m\cp C_{2ts}$ with $2tx$ crossings
(\fig{stripfig}(b)). Choose $t$ with $2ts\ge m(m+1)$. By Glebsky
and Salazar~\cite[Theorem~1]{GS}, $2tx\ge 2ts(m-2)$.
\end{proof}

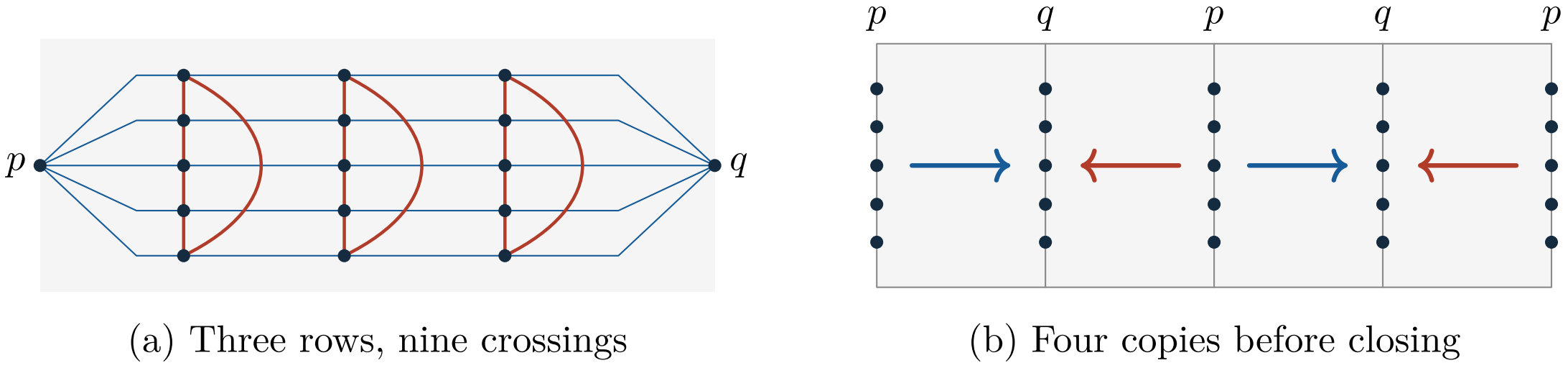
\begin{figure}[!ht]
\centering
\begin{tikzpicture}[font=\small,x=.925cm,y=.83cm,line cap=round]
\begin{scope}
\fill[black!4](-3.36,-1.4)rectangle(3.36,1.4);
\foreach \y in {-1,-.5,0,.5,1}{
\draw[bluecol] (-3.36,0)--(-2.4,\y)--(2.4,\y)--(3.36,0);}
\foreach\x in {-1.93,-.33,1.27}{
 \draw[row](\x,1)--(\x,-1)
 .. controls (\x+1.03,-.44) and (\x+1.03,.44) .. (\x,1);
 \foreach\y in {-1,-.5,0,.5,1}{\vtx{(\x,\y)}}}
\vtx{(-3.36,0)}\vtx{(3.36,0)}
\node[left]at(-3.36,0){$p$};\node[right]at(3.36,0){$q$};
\node at(0,-1.96){(a) Three rows, nine crossings};
\end{scope}
\begin{scope}[xshift=4.6cm]
\foreach \j in {0,1,2,3}{
 \pgfmathsetmacro{\x}{1.68*\j}
 \filldraw[fill=black!4,draw=black!45](\x,-1.35)rectangle(\x+1.68,1.35);
 \ifodd\j
 \draw[redrow,very thick,->](\x+1.33,0)--(\x+.35,0);
 \else
 \draw[bluecol,very thick,->](\x+.35,0)--(\x+1.33,0);
 \fi
}
\foreach \i in {0,...,4}{\foreach\y in {-.85,-.43,0,.43,.85}{\vtx{(1.68*\i,\y)}}}
\foreach \x/\z in {0/p,1.68/q,3.36/p,5.04/q,6.72/p}{\node[above]at(\x,1.33){$\z$};}
\node at(3.36,-1.96){(b) Four copies before closing};
\end{scope}
\end{tikzpicture}
\caption{(a) Three rows and nine crossings. (b) The arrows point from $p$ to $q$ in successive copies. Identify the two outer sides.}\label{stripfig}
\end{figure}

\endgroup
\noindent\textbf{Definition.}\enspace
Let $m\ge3$ and let $s_1,\ldots,s_\ell$ be positive integers with sum $n\ge3$.
Take disjoint copies of $T_{s_1},\ldots,T_{s_\ell}$ and delete their
caps. For $i=1,\ldots,\ell$, join equally labelled vertices in the
last row of strip $i$ and the first row of strip $i+1$, taking indices
modulo $\ell$. We call the resulting graph the \emph{cyclic zip product}
of $T_{s_1},\ldots,T_{s_\ell}$. It is isomorphic to $C_m\cp C_n$.

On the uncapped strips this is the cyclic composition of tiles in the
sense of Dvořák and Mohar~\cite{DM}. Lemma~\ref{zip} does not require
the drawing itself to split into disc drawings.

Glebsky and Salazar~\cite{GS} require, as part of their nonseparation
condition, that for each row $X$ exactly one face of $X$ meets every
other row. In (i) of Lemma~\ref{zip} we prescribe the location only of rows disjoint from $X$. The third
row in (ii) determines a face in which to count arcs.

\section{The Cyclic Zip Product Lemma}\label{units}
\begin{lemma}[Cyclic Zip Product Lemma]\label{zip}
Let $D$ be a drawing of $G=C_m\cp C_n$, where $3\le m\le n$.
Suppose that the following conditions hold.
\begin{enumerate}
\renewcommand\labelenumi{\textup{(\roman{enumi})}}
\setlength{\itemsep}{1pt}
\item For each row $X$, all rows disjoint from $X$ lie in one face $U_X$ of $X$.
\item For any two distinct rows there is a third row disjoint from both.
\end{enumerate}
Then, for every decomposition into strips as above,
\[
         \cdraw(G)\ \ge\ \sum_{i=1}^{\ell}\co(T_{s_i})=(m-2)n .
\]
\end{lemma}

\noindent\textit{Proof.}\enspace Let $D$ satisfy (i) and (ii) of Lemma~\ref{zip}. By Proposition~\ref{strip}
we need to prove $\cdraw(G)\ge(m-2)n$. In \fig{upper}(b) just two
of the $m$ blue edges escape a crossing. We count the shortfall for
each matching and use crossings between rows to make up the difference.
For clarity, we divide the proof into eight parts.

\subsection{The deficit of a blue edge}\label{initial}
Take half a crossing as one unit. At each crossing of two blue edges
give one unit to each edge. Thus a blue edge $e$ receives $b(e)$
units, where $b(e)$ counts its crossings with all other blue edges,
including those of its own column. Each mixed crossing supplies two
units to be assigned to edges of the column involved. Let $a(e)$
count the latter units assigned to $e$, allowing some to go unused.
Define the \emph{deficit} of $e$ by
\[
                  z(e)=\max\{0,2-b(e)-a(e)\}.
\]
Since $|\BB|=mn$ and $2-z(e)\le b(e)+a(e)$, it follows from~\eqref{union} that
\begin{align*}
  2mn-\sum_{e\in\BB}z(e)
   &\le \sum_{e\in\BB}\bigl(b(e)+a(e)\bigr)\\
   &\le 2\cdraw(\BB)+2\cdraw(\RR,\BB)
    =2\cdraw(G)-2\cdraw(\RR).
\end{align*}
Consequently, to prove $\cdraw(G)\ge(m-2)n$ it suffices to show that
\begin{equation}\label{target}
                   \sum_{e\in\BB}z(e)\le4n+2\cdraw(\RR).
\end{equation}
The term $4n$ allows two edges of deficit two in each matching,
as in \fig{upper}(b).

Fix a column $C$. For each row $X$ put $t=t(X,C)=\cdraw(X,C)$ and
call the common vertex $v_X$ of $X$ and $C$ a \emph{contact}. It is
\emph{clean} if $t=0$. The red and blue edges alternate at $v_X$
precisely when $t$ is odd. Indeed, separating the curves in a small
disc about $v_X$ introduces one crossing if the ends alternate and
none otherwise, and the resulting closed curves cross an even number of times.

\begin{figure}[!ht]
\centering
\begin{tikzpicture}[scale=.83]
\begin{scope}[shift={(.95,0)}]
\fill[black!11](0,0)ellipse[x radius=1.94,y radius=1.37];
\draw[row](0,0)ellipse[x radius=1.94,y radius=1.37];
\draw[col]( -3.28,0)--(3.28,0);
\draw[guide,line width=1.65pt](.68,0)--(3.28,0);
\draw[col,-{Stealth[length=2mm]}](-3.23,0)--(-2.47,0);
\foreach\x/\l in {-.66/Y,.68/Z}{\vtx{(\x,0)}\node[below]at(\x,-.04){$v_\l$};}
\vtx{(-3.28,0)}\vtx{(3.28,0)}
\node[above left]at(-1.95,.04){$x_1$};\node[above right]at(1.95,.04){$x_2$};
\node at(0,1.78){$X$};\node at(-2.83,-.95){$U_X$};
\node at(0,-2.2){(a) Leaving and returning to $U_X$};
\end{scope}

\begin{scope}[xshift=9.1cm]
\fill[black!12](.77,0)circle(1.57);
\draw[row](-.77,0)circle(1.57) (.77,0)circle(1.57);
\draw[col,very thick](.8,0)--(2.34,0);
\draw[col,dashed](2.34,0)..controls(3.54,.10)and(3.02,2.48)..(.61,2.48)
 ..controls(.04,2.48)and(-.77,2.42)..(-.77,1.83)
 ..controls(-.77,1.62)and(.87,1.97)..(1.12,1.53)
 ..controls(1.33,1.16)and(1.03,.61)..(.8,0);
\vtx{(.8,0)}\vtx{(2.34,0)}
\node at(-1.4,0){$P$};\node at(1.47,-.88){$X$};
\node[below]at(1.55,0){$e$};
\node at(.71,1.39){$x$};
\draw[black!70,thin](.87,1.44)--(1.10,1.53);
\draw[row](-1.35,1.83) ellipse [x radius=.58,y radius=.23];\vtx{(-.77,1.83)}
\node[left]at(-1.91,1.83){$W$};
\node at(.22,-2.2){(b) An inaccessible edge};
\end{scope}

\end{tikzpicture}
\caption{(a) The return edge is selected if neither intermediate contact is clean. (b) The edge $e$ lies on the side of $X$ opposite $W$.}\label{contacts}
\end{figure}
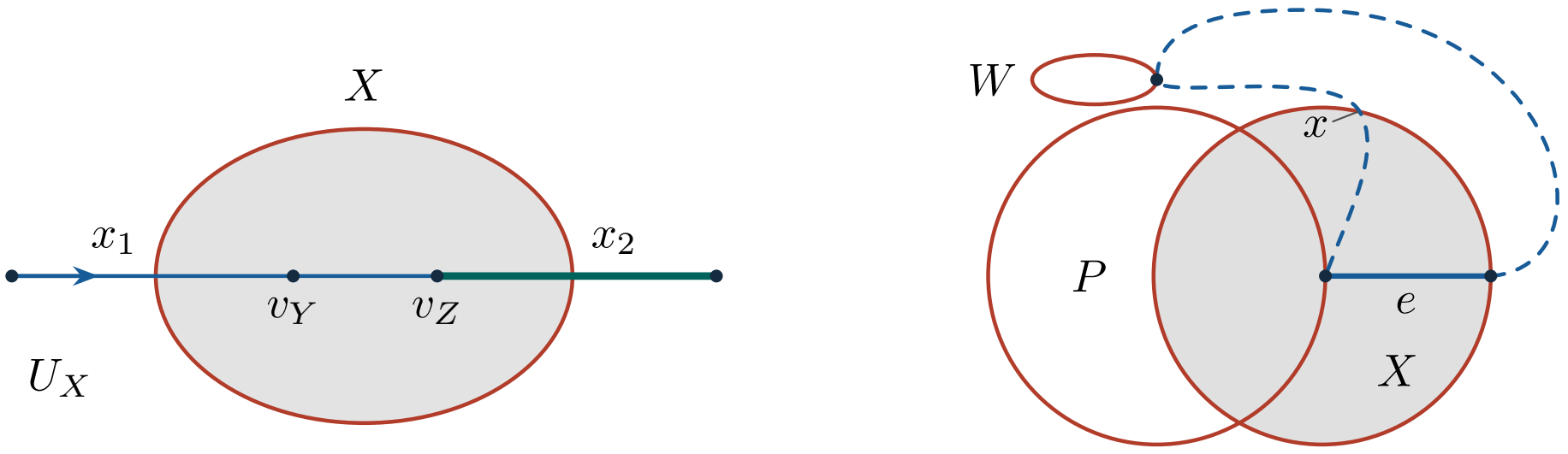

We follow the cyclic order on $C$, even when its drawing has
self-crossings. Traverse $C-v_X$ in one direction, omitting the
two edges incident with $v_X$. Pair each crossing at which the
path leaves $U_X$ with its first subsequent return, if any.
Keep a pair if no clean contact lies between its crossings, and
select the edge on which the path returns to $U_X$.
See \fig{contacts}(a).

Let $f$ be the number of distinct edges selected for $(X,C)$.
The pairs have distinct end crossings, so $2f\le t$. Give two
units to each selected edge and $u=\min\{2,t-f\}$ units to each
blue edge incident with $v_X$. This uses $2f+2u\le2t$ units.
Repeat for every row and column. An edge selected for any pair
keeps the two units from that selection.

We have $u=0$ precisely when $t=0$, and $u=1$ precisely when $t=1$ or
$(t,f)=(2,1)$. In the latter case the open subpath between the two
crossings in $C-v_X$ lies outside $U_X$. It contains neither a clean
contact nor a vertex of a row disjoint from $X$, by the selection
rule and (i).

\subsection{Moving units along a column}\label{extend}
If $t(X,C)=1$, the two portions of $C$ between $v_X$ and the
unique crossing have their interiors in different faces of $X$.
One of these is $U_X$ by (i) and (ii). In \fig{contacts}(b) the edge $e$ from $P$ to $X$ lies in
the other face. Giving it both units of $(X,C)$ removes its deficit
and allows us to extend the next edge back along $e$ to $P$.

More generally, start at each clean contact $v_P$ on $C$ and
proceed in each direction separately. Continue the path by its
next edge $g$, ending at $v_X$, as long as
\begin{enumerate}
\renewcommand\labelenumi{\textup{(\alph{enumi})}}
\setlength{\itemsep}{1pt}
\item $b(g)=0$ and $g$ was not selected in Section~\ref{initial},
\item $t(X,C)=1$ and the unique crossing with $X$ is off the
path from $v_P$ through $g$, and
\item $v_P$ lies outside $U_X$.
\end{enumerate}
At each step move the unit of $(X,C)$ from the edge following $g$
to $g$ itself. Thus $g$ receives both units of this pair. All tests refer to the initial
selections and the drawing.

\begin{property}\label{path}
The rule prescribes at most one move at a contact. The rows visited
by any one of the paths meet pairwise.
\end{property}
\begin{proof}
By (b) and (c) all earlier vertices of the path lie outside $U_X$
in the face containing $v_P$. Their rows therefore meet $X$ by (i).
At $v_X$ only the edge going into the face other than $U_X$ can
receive both units. Following that edge backwards, the first clean
contact is the starting point, since all intermediate contacts have
$t=1$. Thus the move is unique.
\end{proof}

From now on $a(e)$ and $z(e)$ refer to the final assignment.

\subsection{Arcs in a common face}\label{face}
For two rows $X,Y$ we shall count arcs that can be reached from
a third row $W$ disjoint from both. A point of $X$ is \emph{ordinary}
in $X\cup Y$ if $X$ is locally a single arc there and $Y$ is absent.
In particular, a crossing with a blue edge is ordinary. We use the
same convention for $Y$. A region is incident with an arc if its
boundary contains an interior point of the arc.

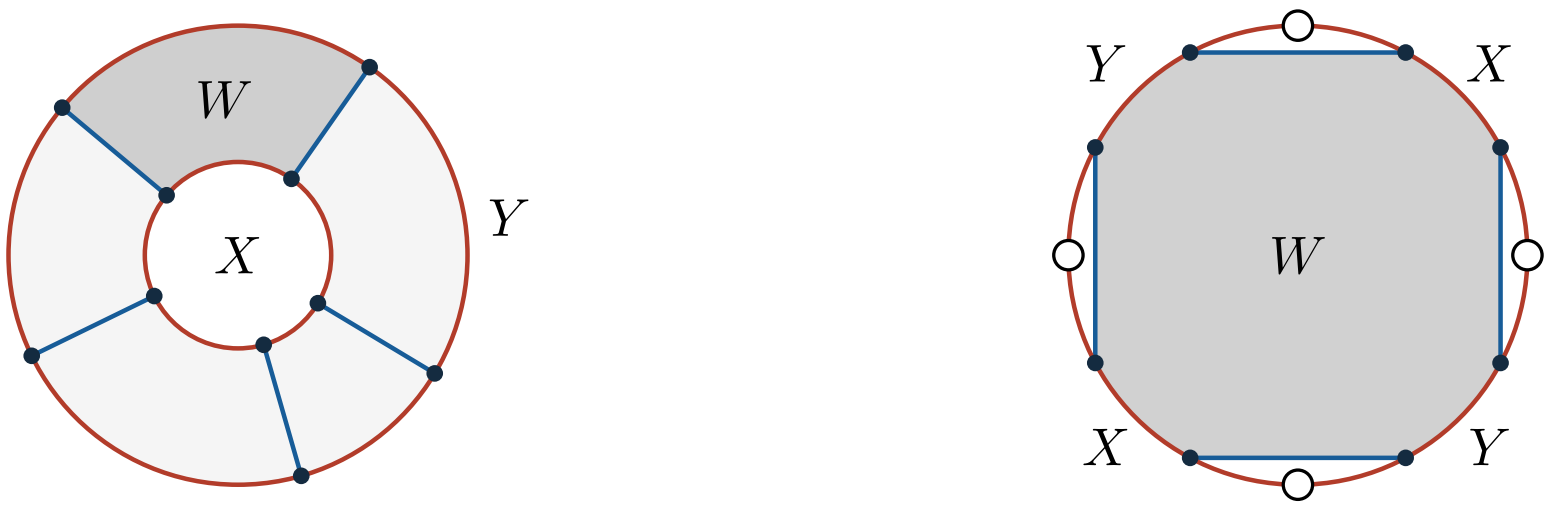
\begin{figure}[!ht]
\centering
\begin{tikzpicture}[scale=.92]
\begin{scope}
\fill[black!4,even odd rule](0,0)circle(1.65) (0,0)circle(.67);
\fill[black!19](55:.67)--(55:1.65)arc(55:140:1.65)--(140:.67)arc(140:55:.67);
\draw[row](0,0)circle(1.65) (0,0)circle(.67);
\foreach\a in {55,140,206,286,329}{
\draw[col](\a:.67)--(\a:1.65);\vtx{(\a:.67)}\vtx{(\a:1.65)}}
\node at(0,0){$X$};\node at(1.95,.27){$Y$};
\node at(-.10,1.12){$W$};
\node at(0,-2.2){(a) Disjoint rows};
\end{scope}
\begin{scope}[xshift=7.62cm]
\fill[black!18](0,0)circle(1.65);
\foreach\a in {0,90,180,270}{
\fill[white](\a-28:1.65)arc(\a-28:\a+28:1.65)--cycle;
\draw[col](\a-28:1.65)--(\a+28:1.65);}
\draw[row](0,0)circle(1.65);
\foreach\a in {0,90,180,270}{
\foreach\b in {-28,28}{\vtx{(\a+\b:1.65)}}
\draw[draw=black,fill=white,line width=.62pt](\a:1.65)circle(3.0pt);}
\foreach\a/\r in {45/X,135/Y,225/X,315/Y}{\node at(\a:1.95){$\r$};}
\node at(0,0){$W$};\node at(0,-2.2){(b) Four changes of row};
\end{scope}
\end{tikzpicture}
\caption{The shaded region contains $W$. In (a) two arcs border this region. In (b) the hollow circles mark changes of row on the boundary.}\label{faces}
\end{figure}

\begin{lemma}\label{visible}
Let $X,Y$ be distinct rows and let $F$ be a face of $X\cup Y$ incident with both.
Let $\mathcal A$ be a finite set of pairwise disjoint simple arcs from
$X$ to $Y$ with interiors in $F$ and ends at ordinary points of
the two curves. If a component of $F\setminus\bigcup\mathcal A$
is incident with every arc, then
\[
                 |\mathcal A|\le\max\{2,k(X,Y)\}.
\]
\end{lemma}
\begin{proof}
From a point of the specified component draw paths to interior
points of all the arcs, staying in the component until the last
point of each path. Remove a thin regular neighbourhood of the
planarized $X\cup Y$ that misses these paths and trims only the
ends of the arcs. The shortened arcs are still incident with a
common component.

If $X$ and $Y$ are disjoint, the resulting region is an annulus.
The arcs joining its boundary components occur in cyclic order,
so each component between them is incident with at most two arcs
(\fig{faces}(a)).

If $X$ and $Y$ meet, the region is a disc. Each arc cuts off a
boundary interval on the side away from the common component.
These intervals have disjoint interiors, since otherwise one arc
would separate another from that component. Each interval contains
a change of row, as in \fig{faces}(b).

Such a change occurs at a crossing of $X$ and $Y$. Two-colour the
faces of $X$ and those of $Y$ separately. At a crossing the four
sectors have distinct pairs of colours, whereas $F$ has just one
pair. Thus $F$ occupies at most one sector at each crossing, and
the intervals account for distinct crossings.
\end{proof}

\subsection{Extending a matching edge}\label{match}
Throughout Sections~\ref{match}--\ref{count} fix consecutive rows
$R,S$, in this order, and their matching $M$.
Each column $C$ contains one edge $e=v_Rv_S$ of $M$. We consider
only edges with $z(e)>0$. Such an edge was never selected, and
$a(e)+b(e)\le1$.

If the unit of $(R,C)$ on $e$ was moved to the preceding edge,
follow the path responsible for this move back to its clean starting contact
$v_P$. Otherwise put $P=R$. Define $Q$ at $v_S$ in the same way,
putting $Q=S$ if there was no move there. The resulting portion of
$C$ has the order
\begin{equation}\label{sequence}
                   v_P,\ldots,v_R,\ v_S,\ldots,v_Q .
\end{equation}
We call the portions from $v_P$ to $v_R$ and from $v_S$ to $v_Q$
the two \emph{extensions} of $e$. They may be trivial.
No edge of either extension was selected or has a blue crossing,
by (a) of Section~\ref{extend}. To see that the extensions are
disjoint, read $C-e$ from both ends. Each nontrivial extension
stops at the first clean contact. If two stopped at the same
contact, its row would meet every other row by Property~\ref{path},
contrary to (ii). The same argument rules out a single extension
reaching the opposite end of $C-e$.

For each unit of deficit we first propose an arc with end rows $(P,S)$
or $(R,Q)$. Group the arcs of $M$ according to this ordered pair.
We call $(R,S)$ the \emph{central group}. For each group $(X,Y)$,
including $(R,S)$, choose one \emph{auxiliary row} $W_{XY}$ disjoint
from both end rows, as in (ii).

\begin{property}\label{miss}
Every choice of $W_{PS}$ misses the whole arc from $v_P$ through
$e$ to $v_S$. Similarly $W_{RQ}$ misses the arc from $v_R$
through $e$ to $v_Q$.
\end{property}
\begin{proof}
Put $W=W_{PS}$. By Property~\ref{path}, each row strictly between
$P$ and $S$ in~\eqref{sequence} meets $P$, and each row after $S$
up to $Q$ meets $S$. Thus $v_W$ lies outside~\eqref{sequence}.
The arc from $v_P$ through $e$ to $v_S$ is a subpath of $C-v_W$
with both ends in $U_W$. All internal contacts have $t=1$. If it
crossed $W$, the first departure from $U_W$ and the first return
would select an edge of this subpath, a contradiction. The proof
for $W_{RQ}$ is symmetric.
\end{proof}

\subsection{Access paths}\label{access}
For an arc proposed for $(X,Y)$ we use a path in $C-e$ from one
end of the arc to $v_W$, where $W=W_{XY}$.
We call it an \emph{access path}. We shall check that the interior
of the arc misses both end rows and that the path leaves the chosen
end on the same side as the arc and never meets either end row again.
We can then join the arc to the path by a small detour around this
end. Thus the interior of the arc lies in the face of $X\cup Y$
containing $W$. Other blue arcs may still separate it from $W$.
We deal with them in Section~\ref{simul}.

\begin{figure}[!ht]
\centering
\begin{tikzpicture}[x=.94cm,y=.79cm]
\draw[col](-2.2,0)--(12.2,0);
\foreach\x/\a in {0/P,4/R,6/S,10/Q}{
\node[above]at(\x,.1){$v_{\a}$};\vtx{(\x,0)}}
\foreach\x in {1.33,2.66,7.34,8.67}{\vtx{(\x,0)}}
\draw[bluecol,ultra thick](4.08,0)--(5.92,0)node[midway,above]{$e$};
\draw[way](0,-.24)--(-2.2,-.24);
\draw[way](10,-.24)--(12.2,-.24);
\node[above]at(-2.2,.1){$v_{W_{PS}}$};
\node[above]at(12.2,.1){$v_{W_{RQ}}$};
\foreach\x in {-2.2,12.2}{\vtx{(\x,0)}}
\draw[black!80](0,-.5)--(0,-.83)--(6,-.83)--(6,-.5);
\node[below]at(2,-.84){$(P,S)$};
\draw[black!80](4,-1.14)--(4,-1.47)--(10,-1.47)--(10,-1.14);
\node[below]at(8,-1.48){$(R,Q)$};
\end{tikzpicture}
\caption{The two choices in Case~1. Brackets mark the arcs. The access paths, indicated by arrows, may overlap on the rest of the column.}\label{routes}
\end{figure}
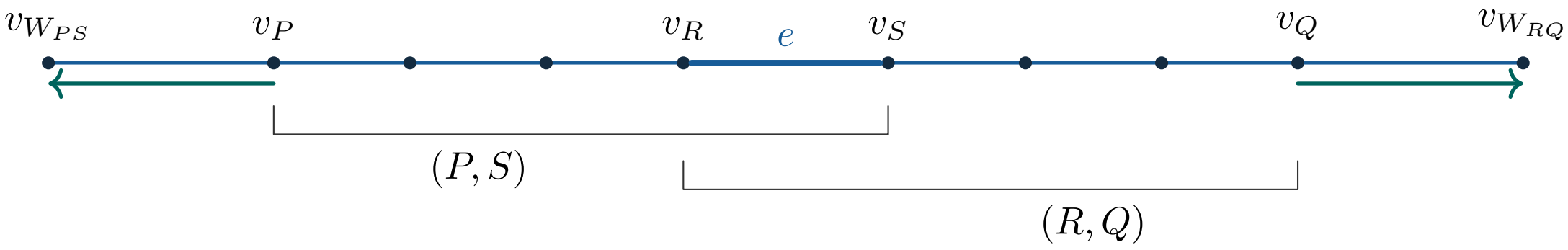

\para{Case 1. $a(e)=0$}
Both $v_P$ and $v_Q$ are clean. Indeed, at either end of $e$
a unit was moved away from $e$, in which case we traced the
extension back to a clean contact, or the initial contribution
was zero. For the group $(P,S)$ take the arc from $v_P$ through
$e$ to $v_S$. Its access path starts at $v_P$ and runs away from
$e$ to the contact with $W_{PS}$. For $(R,Q)$ take the arc from
$v_R$ through $e$ to $v_Q$ and start the access path at $v_Q$,
as in \fig{routes}.

For the first choice, $C$ touches $P$ at $v_P$. If $Q=S$, both
contacts are clean. Otherwise the last step of the path from
$v_Q$ to $v_S$ in Section~\ref{extend} tells us that $t(S,C)=1$,
that $v_Q$ lies outside $U_S$ and that this path misses $S$
except at $v_S$. Write $W=W_{PS}$. Along $C-e$ we encounter
$v_S,v_Q,v_W,v_P$ in this order. Since $v_W$ lies in $U_S$,
the unique crossing with $S$ occurs between $v_Q$ and $v_W$. Thus neither the open arc nor the access path
from $v_P$ meets $S$. The second choice is symmetric.
We propose both choices. If $b(e)=0$, we use both. If $b(e)=1$,
the selection is made in Section~\ref{simul}.
When $P=R$ and
$Q=S$, they give the same central arc $e$ with edge-disjoint
access paths to $W_{RS}$.

\para{Case 2. $a(e)=1$}
Here $b(e)=0$ and $z(e)=1$. The unit on $e$ came from one
of its ends. By symmetry suppose it came from $(S,C)$. Then $Q=S$ and $v_P$ is clean. We use only the pair
$(P,S)$, with $W=W_{PS}$.

Suppose first that $t(S,C)=1$. The unique crossing with $S$
cannot occur on the path from $v_P$ to $v_W$ away from $e$.
Otherwise $v_P$ would lie outside $U_S$, since $v_W$ lies in
$U_S$. The path from $v_P$ through $e$ to $v_S$ would miss this
crossing. The portion up to $v_R$ is trivial or is the path that
caused the move at $v_R$. Since $b(e)=0$ and $e$ was never selected,
the rule of Section~\ref{extend} would continue along $e$ and give
it both units, a contradiction.

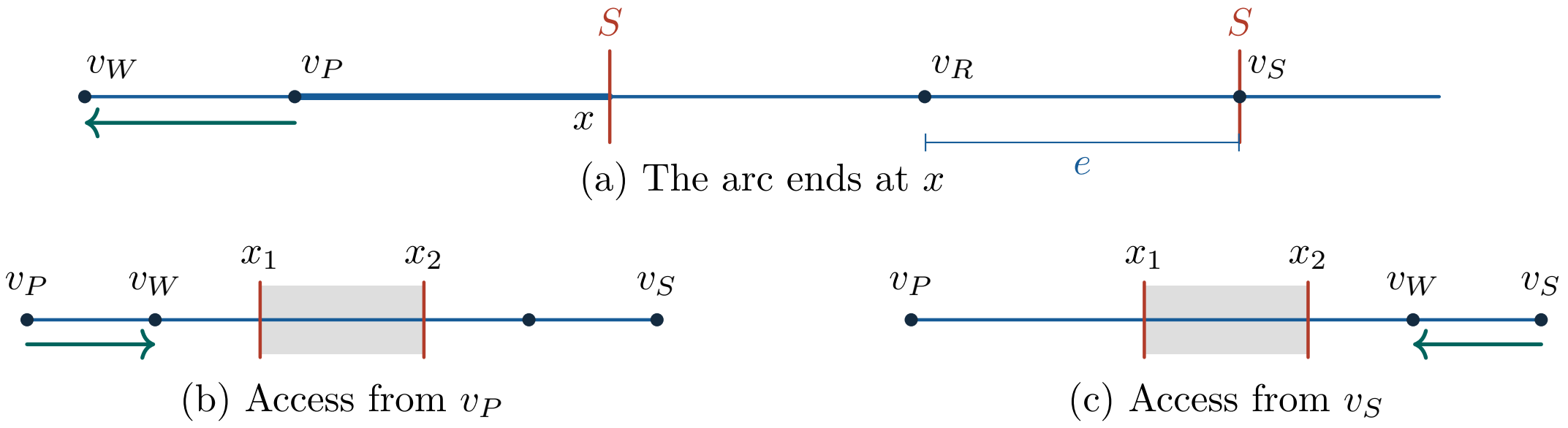
\begin{figure}[!ht]
\centering
\begin{tikzpicture}[x=.95cm,y=.74cm]
\begin{scope}[shift={(.55,2.73)}]
\draw[col](0,0)--(12.9,0);
\draw[bluecol,line width=1.75pt](2,0)--(5,0);
\foreach\x in {5,11}{\draw[row](\x,-.56)--(\x,.56)node[above]{$S$};}
\foreach\x/\y in {0/W,2/P,8/R,11/S}{\vtx{(\x,0)}\node[above] at(\x+.27,.04){$v_\y$};}
\node[below left] at(5,-.01){$x$};
\draw[way](2,-.32)--(0,-.32);
\draw[bluecol,|-|](8,-.56)--(11,-.56)node[midway,below]{$e$};
\node at(6.45,-1.03){(a) The arc ends at $x$};
\end{scope}
\foreach\shift/\w/\s/\la in {0/1.22/0/P,8/4.78/6/S}{
\begin{scope}[xshift=\shift cm]
\draw[col] (0,0)--(6,0);
\draw[way] (\s,-.30)--(\w,-.30);
\fill[black!13] (2.22,-.42)rectangle(3.78,.42);
\draw[col](2.22,0)--(3.78,0);
\foreach\x in {2.22,3.78}{\draw[row] (\x,-.46)--(\x,.46);}
\node[above] at(2.22,.44){$x_1$};\node[above]at(3.78,.44){$x_2$};
\foreach\x/\l in {0/P,6/S}{\vtx{(\x,0)}\node[above]at(\x,.12){$v_{\l}$};}
\vtx{(\w,0)}\node[above] at(\w,.12){$v_W$};
\ifdim\shift pt<1pt \vtx{(4.78,0)}\fi
\node at(3,-1.0){\ifdim\shift pt<1pt (b)\else (c)\fi\ Access from $v_{\la}$};
\end{scope}}
\end{tikzpicture}
\caption{Case~2. In (a) the arc stops at $x$ before it reaches $e$. In (b) and (c) the shaded part of the complementary path between $x_1$ and $x_2$ lies outside $U_S$.}\label{twoways}
\end{figure}

Use the access path from $v_P$ to $v_W$. In the other direction,
start at $v_P$ and stop the arc at its first encounter with $S$.
This may occur even before $v_R$, so the arc need not contain $e$.
Its new end is an ordinary point of $S$ in $P\cup S$, as
illustrated in \fig{twoways}(a).
Since $v_P$ is clean, the arc and the access path leave $v_P$
on the same side of $P$.

Otherwise $(t(S,C),f)=(2,1)$. The two crossings on $C-v_S$ cannot
straddle the clean contact $v_P$. If both were on the arc through
$e$, both would precede $e$, since neither lies on an edge incident
with $v_S$. The selected return edge would then lie in the extension
to $v_R$, a contradiction. Thus both are on the complementary path,
and $v_W$ is not between them by Section~\ref{initial}. Keep the
whole arc through $e$ and approach $v_W$ from whichever end avoids
both crossings. Both ends are tangencies. See \fig{twoways}(b) and (c).

\subsection{Choosing the arcs}\label{simul}
Arcs from different columns can cross only on their matching
edges. Among the edges of $M$ with positive deficit the crossing
pairs are disjoint, since $b(e)\le1$.

Each edge in such a pair has $a(e)=0$ and $z(e)=1$.
If both edges offer only the central group, keep one
edge with its two access paths to represent both units and omit
the other edge. Otherwise choose different groups for the two edges.

Keep all proposals for $b(e)=0$. For each remaining edge with
$b(e)=1$, choose the central group if possible, using either path
if both are available. If both choices are noncentral, choose
$(R,Q)$ unless $e$ crosses an access path proposed for $(R,Q)$
by another column. In that case choose $(P,S)$. We test
\emph{all} proposed paths, including those subsequently discarded.

Within each group the retained arcs are simple and pairwise
disjoint. Assign one access path to each unit, using both paths
when an arc represents two units. The central paths are pairwise
edge-disjoint, since two in the same column run from opposite
ends of $C-e$ to $v_{W_{RS}}$ in Case~1.

\begin{claim}\label{choice}
If a unit's access path crosses another retained arc of its
noncentral group, we can transfer the unit to the central group.
All such transfers can be made simultaneously, keeping the central
arcs pairwise disjoint and their access paths pairwise edge-disjoint.
\end{claim}

\begin{proof}
Let $x$ be such a crossing. The path and the arc it crosses come
from different columns, since a column offers at most one arc
to a given noncentral group. No extension has a blue crossing,
so $x$ lies on the matching edge $e$ of the arc. Thus $b(e)=1$.
Since the path uses no edge of $M$, $e$ belongs to no crossing pair.

The two choices for $e$ were noncentral, since otherwise we would
have chosen the central group. We could not have chosen $(R,Q)$,
since the obstructed path itself would have ruled out that choice.
Hence we chose $(P,S)$ with $P\ne R$ and rejected $(R,Q)$
with $Q\ne S$. Some path proposed for $(R,Q)$ must therefore
cross $e$. Both paths cross $e$ at $x$, its only blue crossing. As no
three edges cross at a point, they use the same edge at $x$
(\fig{reroute}(a)). Hence a single column $C'$, with matching
edge $e'$, offered both choices in Case~1. Both extensions of $e'$
are nontrivial, so $t(R,C')=t(S,C')=1$.

We now transfer the obstructed unit of $C'$ from $(P,S)$ to
$(R,S)$, using $e$ itself as its new representative. The two proposals for $e$ show that its interior
misses both $R$ and $S$. It also misses $W=W_{RS}$, since its
ends lie in $U_W$ and a crossing with $W$ would select $e$ on
the first return.

The path proposed by $C'$ for $(P,S)$ avoids $S$ and reaches
$W_{PS}$, so $x\in U_S$. Similarly $x\in U_R$. Let $v'_W$ be the
contact of $C'$ with $W$. The subpath of $C'-e'$ from $v'_W$ to
$x$ avoids both ends of $e'$. Its endpoints lie in $U_R\cap U_S$,
so it crosses each of $R,S$ an even number of times. As $C'$
crosses each just once, this subpath misses both. It therefore
gives access to $e$ at $x$ in the face of $R\cup S$ containing $W$
(\fig{reroute}(b)).

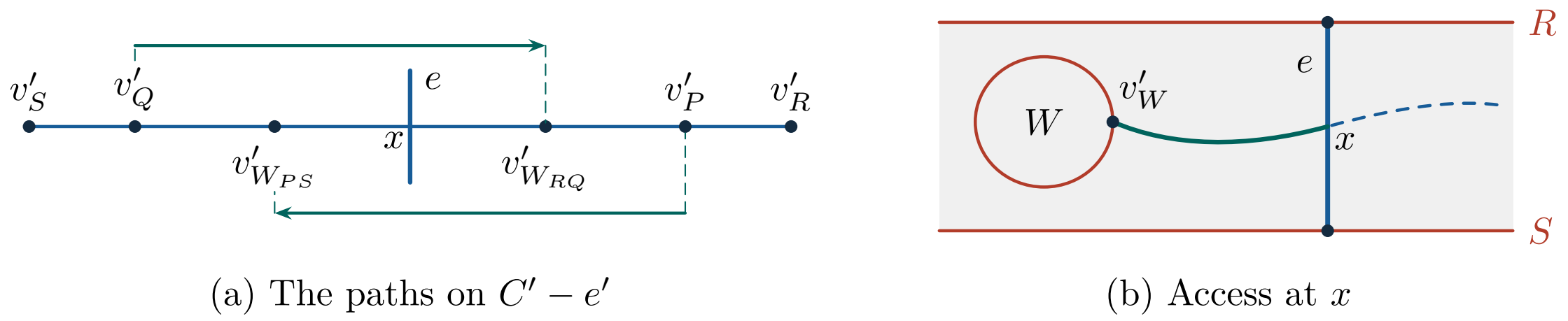
\begin{figure}[!ht]
\centering
\begin{tikzpicture}[x=1cm,y=.88cm]
\begin{scope}
\draw[col](0,0)--(7.2,0);
\foreach\x/\r in {0/S,1/Q,6.2/P,7.2/R}{\vtx{(\x,0)}\node[above] at(\x,.02){$v'_\r$};}
\foreach\x/\r in {2.32/{PS},4.88/{RQ}}{\vtx{(\x,0)}\node[below]at(\x,-.05){$v'_{W_{\r}}$};}
\draw[guide,thick,-{Stealth[length=1.6mm]}](1,.87)--(4.88,.87);
\draw[guide,thick,-{Stealth[length=1.6mm]}](6.2,-.93)--(2.32,-.93);
\draw[guide,densely dashed] (1,.71)--(1,.87) (4.88,.87)--(4.88,.04)
 (6.2,-.93)--(6.2,-.07) (2.32,-.93)--(2.32,-.70);
\draw[col,very thick](3.6,-.60)--(3.6,.6);
\node[right] at(3.6,.49){$e$};\node[below left,inner sep=1.3pt]at(3.6,0){$x$};
\node at(3.6,-1.82){(a) The paths on $C'-e'$};
\end{scope}
\begin{scope}[xshift=8.6cm]
\fill[black!6] (0,-1.12)rectangle(5.42,1.12);
\draw[row](0,1.12)--(5.42,1.12)node[right]{$R$};
\draw[row](0,-1.12)--(5.42,-1.12)node[right]{$S$};
\draw[row](.99,.05)ellipse[x radius=.65,y radius=.7];
\node at(.99,.05){$W$};
\draw[col,line width=1.3pt](3.67,1.12)--(3.67,-1.12);
\vtx{(3.67,1.12)}\vtx{(3.67,-1.12)}
\draw[col,dashed] (1.64,.05)..controls (2.19,-.22)and(2.89,-.24)..(3.67,0)
 ..controls(4.37,.22)and(4.92,.30)..(5.36,.22);
\draw[guide,line width=1.22pt](1.64,.05)..controls (2.19,-.22)and(2.89,-.24)..(3.67,0);
\vtx{(1.64,.05)}\node[above right]at(1.56,.04){$v'_W$};
\node[below right,inner sep=1.6pt]at(3.67,0){$x$};
\node[left]at(3.67,.67){$e$};
\node at(2.73,-1.82){(b) Access at $x$};
\end{scope}
\end{tikzpicture}
\caption{(a) Both proposed paths on $C'-e'$ use the edge through $x$. (b) The new access path runs from $v'_W$ to $x$, where $W=W_{RS}$.}\label{reroute}
\end{figure}

Choose one such crossing for each obstructed unit before making
any transfers. Each such $C'$ has just one $(P,S)$ proposal and
no central proposal. Thus the new paths lie in distinct columns,
none containing an old central path. Two transfers cannot use the
same $e$, since its unique blue crossing determines $C'$ and hence
the obstructed unit. The new edges share no ends with old central
arcs, since their columns offered no central proposal. Their only
blue crossings are with edges outside $M$, so all central arcs
remain disjoint. Each transferred unit loses its old
representative. All other units keep theirs.
\end{proof}

\subsection{Visible and hidden arcs}\label{count}
Each unit of deficit now has one representative. Only a central arc can
represent two units. For each group $(X,Y)$ cut the face of
$X\cup Y$ containing $W=W_{XY}$ along the arcs of the group.
An arc incident with the component containing $W$ is \emph{visible}.
The others are \emph{hidden}. Cutting along visible arcs alone can
only enlarge this component, so Lemma~\ref{visible} gives at most
$\max\{2,k(X,Y)\}$ visible arcs.

A unit's access path avoids $X\cup Y$ except possibly at its
last point. Starting at $W$, it stays in the component containing
$W$ until it meets an arc. This first arc is visible. If the path
first reaches an end of its own arc, the same-side detour of
Section~\ref{access} gives access to its interior. In a noncentral
group the path meets only its own arc by Claim~\ref{choice}.
Thus all arcs are visible and the group accounts for at most
$\max\{2,k(X,Y)\}$ units.

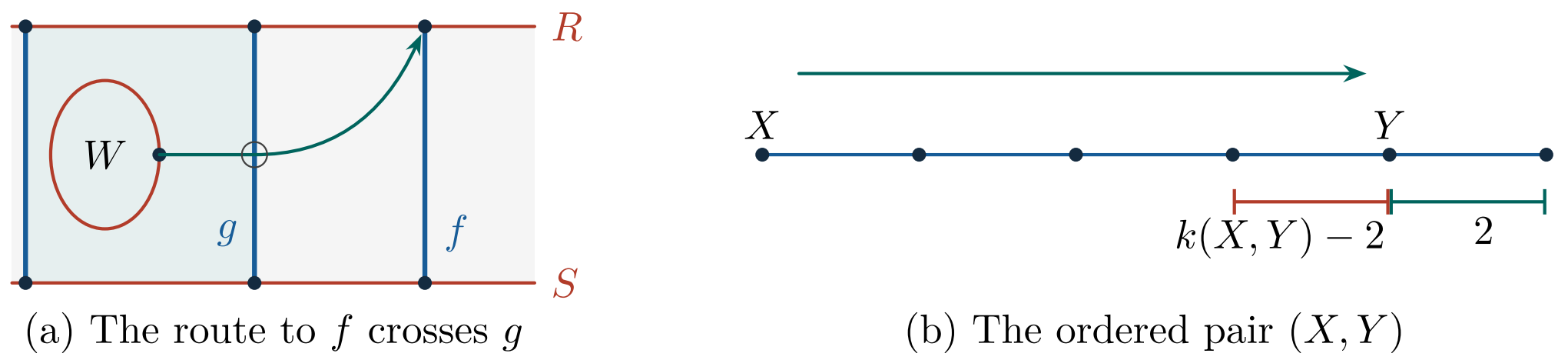
\begin{figure}[!ht]
\centering
\begin{tikzpicture}[font=\small,x=.9cm,y=.75cm,line cap=round]
\begin{scope}
\fill[black!4](0,-1.47)rectangle(5,1.47);
\fill[guide!10](.13,-1.47)rectangle(2.32,1.47);
\draw[redrow,thick](0,-1.47)--(5,-1.47)node[right]{$S$};
\draw[redrow,thick](0,1.47)--(5,1.47)node[right]{$R$};
\foreach \x in {.13,2.32,3.95}{
 \draw[bluecol,very thick](\x,-1.47)--(\x,1.47);
 \vtx{(\x,-1.47)}\vtx{(\x,1.47)}}
\draw[redrow,thick](.89,0)ellipse[x radius=.52,y radius=.85];
\vtx{(1.41,0)}
\node at(.89,0){$W$};
\draw[guide,thick,-{Stealth[length=1.75mm]},shorten >=2.1pt](1.41,0)--(2.32,0)
 ..controls(3.02,0)and(3.54,.39)..(3.95,1.47);
\draw[black!75,line width=.42pt](2.32,0)circle(3.1pt);
\node[bluecol,inner sep=1pt]at(2.06,-.90){$g$};
\node[bluecol,inner sep=1pt]at(4.25,-.90){$f$};
\node at(2.5,-2.04){(a) The route to $f$ crosses $g$};
\end{scope}
\begin{scope}[xshift=6.46cm]
\draw[bluecol,thick](0,0)--(7.5,0);
\foreach\x in {0,1.5,3,4.5,6,7.5}{\vtx{(\x,0)}}
\node[above]at(0,0){$X$};\node[above]at(6,0){$Y$};
\draw[guide,thick,|-|](6,-.54)--(7.5,-.54);
\node[below]at(6.9,-.54){$2$};
\draw[redrow,thick,|-|](4.5,-.54)--(6,-.54);
\node[below]at(4.95,-.54){$k(X,Y)-2$};
\draw[guide,thick,-{Stealth[length=2mm]}](.35,.93)--(5.78,.93);
\node at(3.75,-2.04){(b) The ordered pair $(X,Y)$};

\end{scope}
\end{tikzpicture}
\caption{(a) The path to the hidden arc $f$ first crosses the visible arc $g$. (b) The two charges for $(X,Y)$ occur on opposite sides of $Y$.}\label{pay}
\end{figure}

In the central group let $V_i$ count the visible arcs representing
$i$ units, $i=1,2$, and let $H$ count the \emph{units} represented
by hidden arcs. For each such unit the path first crosses the
interior of a visible arc (\fig{pay}(a)), even if the path ends at $x$
as in Claim~\ref{choice}.

Central arcs lie on edges of $M$. Central access paths use only
edges outside $M$. Two paths with the same first crossing would
therefore share the edge outside $M$, contrary to Claim~\ref{choice}.
An arc counted by $V_2$ has no blue crossing except possibly with
an omitted edge of $M$, which no path uses. Each arc counted by
$V_1$ has at most one blue crossing. Thus the first crossings
assign the $H$ units to distinct arcs counted by $V_1$. Hence
$H\le V_1$, and the number of units in the central group is
\[
 V_1+2V_2+H\le 2(V_1+V_2)\le 2\max\{2,k(R,S)\}.
\]

\subsection{Summing over the matchings}\label{sum}
Allow four units for each matching. For each \emph{ordered} pair
$(X,Y)$ of meeting rows, allow $k(X,Y)$ units, in two parts of
size $2$ and $k(X,Y)-2$. We charge whole groups as follows.

\para{The central group}
Use the four units of $M$. If $R$ and $S$ meet, use also the
second parts of $(R,S)$ and $(S,R)$. This gives exactly
$2\max\{2,k(R,S)\}$ units.

\para{The noncentral groups}
For $(P,S)$ with $P\ne R$, use the first part of $(P,R)$ and,
if $P$ meets $S$, the second part of $(P,S)$. The first part
exists by Property~\ref{path}. This gives
$2+\max\{0,k(P,S)-2\}=\max\{2,k(P,S)\}$ units.
For $(R,Q)$ with $Q\ne S$, use the first part of $(Q,S)$ and,
if $Q$ meets $R$, the second part of $(Q,R)$.

\para{No part is used twice}
Fix an ordered pair $(X,Y)$ of meeting rows. Cut the cyclic order
at a row disjoint from $X$, which exists by (ii). Every charge
to $(X,Y)$ follows an interval from $X$ to $Y$ in which each row
after $X$ meets $X$. Indeed, for $X=P$ the extension goes from $P$
through successive rows to $R$, and we continue to $S$ only if it
meets $P$. For $X=Q$ the order is reversed. For a central charge
the interval is a single step. Thus no such interval contains the
cut row, and all charges follow the same direction from $X$ to $Y$.

In this direction the first part can occur only at the matching
leaving $Y$, in the group joining $X$ to the next row after $Y$.
The second part can occur only at the matching entering $Y$, in
the group joining $X$ to $Y$ (\fig{pay}(b)). This last group is
central if $X$ immediately precedes $Y$. In either case the matching
and the direction determine a unique group for each part.

Summing over all matchings and ordered pairs, we obtain
\[
 \sum_{e\in\BB}z(e)\le 4n+\sum_{X\ne Y}k(X,Y)
                   \le 4n+2\cdraw(\RR).
\]
The sum over ordered pairs counts each crossing between distinct rows twice and
omits self-crossings. This proves~\eqref{target} and completes the
proof of Lemma~\ref{zip}.\hfill$\square$

\section{Proof of Theorem~\ref{main}}\label{reduce}
The upper bound follows from \fig{upper}. Suppose that the lower
bound fails and choose a counterexample with $m+n$ minimum. Let
$D$ be an optimal drawing. Then $\cdraw(G)\le(m-2)n-1$. We verify
the two hypotheses of Lemma~\ref{zip}, interchanging rows and
columns if necessary when $m=n$.

\para{Condition (i)}
Deleting the edges of a row $X$ and suppressing the resulting
vertices of degree two gives $C_m\cp C_{n-1}$ for $n\ge4$.
Erasing loops in the concatenated arcs if necessary, we lose at
least $w(X)$ crossings. By minimality,
\[
 w(X)\le
 \begin{cases}
 m-3 &\text{if }m<n,\\
 n-1 &\text{if }m=n.
 \end{cases}
\]
Indeed, the smaller product has crossing number $(m-2)(n-1)$
in the first case and $n(n-3)$ in the second. For $m=n=3$ the
bound follows directly from $w(X)\le\cdraw(G)$.

Since $w(X)<m$, some column has no crossing with $X$. Removing
its point on $X$ leaves a connected curve disjoint from $X$ and
containing a vertex of every other row. All rows disjoint from
$X$ therefore lie in the face containing this curve. For $m=n$
the argument works for either family.

\para{Condition (ii)}
Suppose two rows have no third row disjoint from both. Each of
the other $n-2$ rows crosses at least one of the two, hence
contributes at least two crossings by parity. Deleting the two rows
therefore removes at least $2(n-2)$ crossings between rows. If
$m<n$, this contradicts the upper bound $2(m-3)$ on the sum of
their weights.

Let $m=n$. If (ii) fails in both families, take a witnessing pair
of rows and a witnessing pair of columns. The first pair accounts
for at least $2(n-2)$ red--red crossings and the second for at
least $2(n-2)$ blue--blue crossings. These sets are disjoint.
For $n=3,4$, already $4(n-2)\ge n(n-2)$. For $n\ge5$, delete the
edges of the four cycles, discard the four isolated vertices and
suppress the vertices of degree two. The remaining vertices on
each surviving cycle keep their cyclic order, giving $C_{n-2}\cp C_{n-2}$.
As before, we can erase any loops without adding crossings.
By minimality,
\[
 \cdraw(G)\ge 4(n-2)+(n-2)(n-4)=n(n-2),
\]
again a contradiction. We may therefore take as rows a family
satisfying (ii).

Lemma~\ref{zip} now gives $\cdraw(G)\ge(m-2)n$, contrary to
our choice of $D$.\hfill$\square$

\clearpage
\begingroup\interlinepenalty=10000\relax
\hyphenpenalty=10000\parfillskip=0pt plus .67\linewidth\relax
\noindent\textbf{Data availability.} Data sharing is not applicable to this
article as no new data were created or analyzed in this study.\par

\smallskip
\noindent\textbf{Conflict of interest.} The authors declare that they have
no known competing financial interests or personal relationships that
could have appeared to influence the work reported in this paper.\par

\section*{Declaration of generative AI use}
The authors proposed the cyclic zip approach and provided the overall
idea of the proof. ChatGPT (OpenAI) was used to help simplify the
argument, prepare the English text and figures, and write the Lean 4
code. The authors take full responsibility for the content of the paper.\par\endgroup


\begin{thebibliography}{99}
\fontsize{10}{11.1}\selectfont
\setlength{\itemsep}{.35pt plus .2pt minus .35pt}
\bibitem{AR} J. Adamsson and R. B. Richter,
\href{https://doi.org/10.1016/j.jctb.2003.05.001}{Arrangements, circular arrangements and the crossing number of $C_7\times C_n$},
J. Combin. Theory Ser. B \textbf{90} (2004), 21--39.
\bibitem{ARR6} M. Anderson, R. B. Richter and P. Rodney,
The crossing number of $C_6\times C_6$, Congr. Numer. \textbf{118} (1996), 97--107.
\bibitem{ARR7} M. Anderson, R. B. Richter and P. Rodney,
The crossing number of $C_7\times C_7$, Congr. Numer. \textbf{125} (1997), 97--117.
\bibitem{BR} L. W. Beineke and R. D. Ringeisen,
\href{https://doi.org/10.1002/jgt.3190040203}{On the crossing numbers of products of cycles and graphs of order four},
J. Graph Theory \textbf{4} (1980), 145--155.
\bibitem{BP} D. Bokal,
\href{https://doi.org/10.1016/j.jctb.2006.06.003}{On the crossing numbers of Cartesian products with paths},
J. Combin. Theory Ser. B \textbf{97} (2007), 381--384.
\bibitem{BT} D. Bokal,
\href{https://doi.org/10.1002/jgt.20258}{On the crossing numbers of Cartesian products with trees},
J. Graph Theory \textbf{56} (2007), 287--300.
\bibitem{DR} A. M. Dean and R. B. Richter,
\href{https://doi.org/10.1002/jgt.3190190113}{The crossing number of $C_4\times C_4$},
J. Graph Theory \textbf{19} (1995), 125--129.
\bibitem{DM} Z. Dvořák and B. Mohar,
\href{https://doi.org/10.1002/jgt.21912}{Crossing numbers of periodic graphs},
J. Graph Theory \textbf{83} (2016), 34--43.
\bibitem{FKKM} S. Felsner, K. Knauer, Y. Kogo and B. Miraftab,
\href{https://doi.org/10.4230/LIPIcs.GD.2026.31}{1-Planar drawings of products of cycles},
in \emph{34th International Symposium on Graph Drawing and Network Visualization (GD 2026)},
LIPIcs \textbf{396} (2026), 31:1--31:14.
\bibitem{GS} L. Yu. Glebsky and G. Salazar,
\href{https://doi.org/10.1002/jgt.20016}{The crossing number of $C_m\times C_n$ is as conjectured for $n\ge m(m+1)$},
J. Graph Theory \textbf{47} (2004), 53--72.
\bibitem{HKS} F. Harary, P. C. Kainen and A. J. Schwenk,
Toroidal graphs with arbitrarily high crossing numbers, Nanta Math. \textbf{6} (1973), 58--67.
\bibitem{JS} H. A. Juarez and G. Salazar,
\href{https://doi.org/10.1006/jctb.2000.2015}{Drawings of $C_m\times C_n$ with one disjoint family II},
J. Combin. Theory Ser. B \textbf{82} (2001), 161--165.
\bibitem{K05} M. Klešč,
\href{https://doi.org/10.7151/dmgt.1272}{Some crossing numbers of products of cycles},
Discuss. Math. Graph Theory \textbf{25} (2005), 197--210.
\bibitem{KRS} M. Klešč, R. B. Richter and I. Stobert,
\href{https://dblp.org/rec/journals/jgt/KlescRS96}{The crossing number of $C_5\times C_n$},
J. Graph Theory \textbf{22} (1996), 239--243.
\bibitem{OHD} Z. Ouyang, Y. Huang, F. Dong and E. G. Tay,
\href{https://doi.org/10.1002/jgt.22613}{Zip product of graphs and crossing numbers},
J. Graph Theory \textbf{96} (2021), 289--309.
\bibitem{RS} R. B. Richter and G. Salazar,
The crossing number of $C_6\times C_n$,
Australas. J. Combin. \textbf{23} (2001), 135--143.
\bibitem{RT} R. B. Richter and C. Thomassen,
\href{https://doi.org/10.1007/BF02574034}{Intersections of curve systems and the crossing number of $C_5\times C_5$},
Discrete Comput. Geom. \textbf{13} (1995), 149--159.
\bibitem{RB} R. D. Ringeisen and L. W. Beineke,
\href{https://doi.org/10.1016/0095-8956(78)90014-X}{The crossing number of $C_3\times C_n$},
J. Combin. Theory Ser. B \textbf{24} (1978), 134--136.
\bibitem{Sal} G. Salazar,
\href{https://doi.org/10.1006/jctb.1998.1890}{Drawings of $C_m\times C_n$ with one disjoint family},
J. Combin. Theory Ser. B \textbf{76} (1999), 129--135.
\bibitem{SU} G. Salazar and E. Ugalde,
\href{https://doi.org/10.1007/s00373-003-0549-5}{An improved bound for the crossing number of $C_m\times C_n$: a self-contained proof using mostly combinatorial arguments},
Graphs Combin. \textbf{20} (2004), 247--253.
\end{thebibliography}
\end{document}